\documentclass[12pt,oneside,leqno]{amsart}
\usepackage[margin=1.25in]{geometry}
\usepackage{amsmath,amssymb,amsthm,amscd,amsfonts}
\usepackage{stmaryrd}
\usepackage[hidelinks]{hyperref}
\usepackage{tikz}
\usepackage{xcolor}
\usepackage{mathrsfs}
\usepackage{graphicx}
\usepackage{quiver}
\usepackage{color}
\usepackage{enumerate}

\usepackage[nobysame]{amsrefs}

\makeatletter
\renewcommand{\eqref}[1]{\textup{(\ignorespaces\ref{#1}\unskip\@@italiccorr)}}
\def\maketag@@@#1{\hbox{\m@th\normalfont\bfseries#1}}
\makeatother

\usepackage{soul}

\newtheorem{theorem}{Theorem}[section]
\newtheorem{lemma}[theorem]{Lemma}
\newtheorem{proposition}[theorem]{Proposition}

\newtheorem{theoremm}{Theorem}
\theoremstyle{definition}
\newtheorem{definition}[theorem]{Definition}
\newtheorem{example}[theorem]{Example}
\newtheorem{question}[theorem]{Question}
\newtheorem{remark}[theorem]{Remark}

\newcommand{\N}{\mathbb{N}}
\newcommand{\B}{\mathbb{B}}
\newcommand{\E}{\mathbb{E}}
\newcommand{\U}{\mathcal U}
\renewcommand{\S}{\mathbb{S}}

\newcommand{\ra}{\rightarrow}

\newcommand{\im}{\operatorname{Im}}
\newcommand{\diam}{\operatorname{diam}}
\renewcommand{\int}{\operatorname{int}}
\newcommand{\mesh}{\operatorname{mesh}}

\begin{document}
	\title[Fundamental groups of berberings of Peano continua]{Fundamental groups of berberings of Peano continua}


\author{Adam Call}
\address{Department of Mathematics, Brigham Young University, Provo, UT 84602, USA} 
\email{adamcall@mathematics.byu.edu}

\author{Logan Kennedy}
\address{Department of Mathematics, Brigham Young University, Provo, UT 84602, USA}
\email{logan.kennedy@mathematics.byu.edu}

\author{Curtis Kent}
\address{Department of Mathematics, Brigham Young University, Provo, UT 84602, USA}
\email{curtkent@mathematics.byu.edu}

\author{Shogo Starr} 
\address{Department of Mathematics, Brigham Young University, Provo, UT 84602, USA}
\email{shogostarr@mathematics.byu.edu}





\begin{abstract}
    Eda constructed an embedding of a space $X$ into a space $\B X$ such that $\B X$ is not semi-locally simply connected at any point of $X$ and $\B X\backslash X$ is a null sequence of arcs.
    We introduce a new approach to this construction and show that, up to homotopy equivalence, $\B X$ does not depend on the choices made in the construction. If $X$ is simply connected and locally simply connected, we show that the fundamental group of $\B X$ is the quotient of the fundamental group of a one-dimensional space.  Under the same hypotheses, we show that any homomorphism from $\pi_1(\B X)$ to the Hawaiian earring group is induced by a continuous function provided it maps a dense set of the attached loops non-trivially.
\end{abstract}

\begingroup
\def\uppercasenonmath#1{} 
\let\MakeUppercase\relax 
\maketitle
\endgroup
	\section{Introduction}

    There has been extensive work regarding the rigidity of fundamental groups of planar and one-dimensional spaces, see \cite{eda98, ConnerKent2019, kent18, Eda2010, Kent2021}.  In an attempt to construct new spaces that exhibit this same type of rigidity, Eda showed that any simply connected, locally simply connected, metric space $X$ embeds in a metric space $\B X$ such that $\B X \backslash X$ is a null sequence of arcs and the fundamental group of $\B X$ determines the homeomorphism type of $X$  \cite[Corollary 3.5 \& 3.6]{Eda2021}.  In essence, one attaches a null sequence of circles at a dense set of points in $X$ to construct $\B X$.

    We will refer to the construction of attaching a null sequence of circles to $X$ as a \emph{berbering} of $X$, and we will denote the resulting space by $\B X$.  (Modern berber carpet has a loop pile construction, i.e., small loops of material are attached to a small grid on the backing to create the carpet.)  Berbering is a natural way to build spaces that have many key rigidity properties while not being one-dimensional or planar.
    
    In general, we will not require that berberings attach circles at a dense set of points.  However, we will show that when considering berberings constructed using a dense set of points, the homotopy type of $\B X$ does not depend on the chosen set of points (see Lemma \ref{lem: homotopy type of well berberings}). 

    The following question was asked by Jeremy Brazas in his problem list,\\ see https://wildtopology.com/problemlist.  
    
    \begin{question}\label{quest: weak one-skeleton}
        Let $X$ be a Peano continuum.  Does there exist a one-dimensional Peano continuum $Y$ and a continuous map $f: Y \to X$ such that the induced homomorphism $f_*:\pi_1(Y,y_0)\to \pi_1\big(X, f(y_0)\big)$ is surjective?
    \end{question}

    The usefulness of such a $Y$ arises from being able to adapt word arguments for fundamental groups of one-dimensional spaces, for example \cite{cc1, cc3, ce, AkiyamaDorferThuswaldnerWinkler2009}.  However, for spaces which are not semi-locally simply connected building homomorphism that are surjective can be very difficult.  In fact at times the topologies introduce obstructions to such constructions.  For example, there is no surjective homomorphism from the fundamental group of the Hawaiian earring  to the fundamental group of two Hawaiian earrings joined by an arc \cite[Theorem 1.2]{eda}.
    Eda and Conner in \cite{ce} show that for some one-dimensional Peano continua, the topological space can be re-constructed from the fundamental group.  Thus in some sense the fundamental group retains much of the topological information of such spaces.  Here we will show that Brazas's question has a positive answer when considering berberings of simply connected, locally simply connected Peano continua.

    \begin{theoremm}[Theorem \ref{ShogoMainTheorem}]
       For every simply connected, locally simply connected Peano continuum $X$, there exists a berbering $\B I$ of $I=[0,1]$ and a continuous map $f:\B I\rightarrow \mathbb{B}X$ such that the induced homomorphism $f_*:\pi_1(\B I,y_0)\rightarrow \pi_1(\mathbb{B}X,x_0)$ is surjective.
    \end{theoremm}

    Thus, when studying the fundamental group of these berberings, one can use a similar word structure to the one used for the fundamental group of the Hawaiian earring.  This result is surprising since it shows that $\pi_1$-surjective maps can increase the dimension of the set of points at which a space is not semi-locally simply connected.

\begin{definition}\label{defn: wild set}
    Suppose that $\varphi : \pi_1(X, x_0) \rightarrow \pi_1(Y, y_0)$ is a homomorphism. Let $W_\varphi(X)$ be the set of points $x \in X$ with the property that every neighborhood of $x$ contains a loop $\alpha$ such that $\varphi ([\overline\beta*\alpha*\beta])$ is nontrivial for some path $\beta:\bigl(I, 0,1\bigr)\to \bigl(X,\alpha(0), x_0\bigr)$.  Note this is independent of the choice of path from $\alpha(0)$ to $x_0$.   If $\varphi$ is the identity homomorphism, we will denote $W_\varphi(X)$ by $W(X)$.
\end{definition}

 In \cite{Eda2021}, Eda showed that every homomorphism from the fundamental group of the Hawaiian earring, denoted $\E$, to the fundamental group of a berbering of a simply connected, locally simply connected Peano continuum is induced by a continuous map up to conjugation.  Considering homomorphisms going the other direction, we prove the following result

    \begin{theoremm}[Theorem \ref{centralTheoremAdam}]
		Let $X$ be a simply connected and locally simply connected Peano continuum and $x_0\in X$. For every homomorphism $\varphi : \pi_1 (\B X, x_0 ) \rightarrow \pi_1 (\E , \mathbf{0})$ such that $X = W_\varphi(X)$, there exists a continuous function $f: (\B X, x_0) \rightarrow (\E , \mathbf{0})$ and a loop $\alpha: I \rightarrow \E$ such that $\hat{\alpha} \circ f_* = \varphi$. Furthermore, $\alpha$ is unique up to homotopy.
	\end{theoremm}

    
\section{Notations and conventions}
	
    We will use $I$ to denote the unit interval $[0,1]$. We will use $B_\epsilon(x) \subseteq X$ to denote the open metric ball of radius $\epsilon>0$ about $x$. We will use $*$ to denote the concatenation of paths. For a path $\alpha: I \to X$, we use $\overline{\alpha}$ to denote $\alpha(1-t)$. We will denote the change of basepoint isomorphism induced by $\alpha$ by $\hat\alpha: \pi_1\bigl(X, \alpha(0)\bigr) \to \pi_1\bigl(X, \alpha(1)\bigr)$, i.e., $\hat\alpha\bigl([g]\bigr) = [\overline\alpha*g*\alpha]$.  

    We will say that two paths $f, g : I \rightarrow X$ are \emph{homotopic (relative to endpoints)} if there exists a continuous map $H : I \times I \rightarrow X$ such that $H(t, 0) = f(t)$ and $H(t, 1) = g(t)$ with the property that $H(0,s) = f(0) = g(0)$ and $H(1,s) = f(1) = g(1)$. We will write that $f \simeq g$ and use $[g]$ to denote the equivalence class of $g$.  We will say a loop $\alpha: I \to X$ is \emph{essential} if it is not nullhomotopic.

\begin{definition}[\cite{Eda2021}] \label{BerberingDefinition}
    Let $\tilde C_i = \left\{ (x,y)\mid (x + \frac{1}{i})^2 + y^2 = \frac{1}{i^2} \right\}$.  Then the Hawaiian Earring is  $\E=  \bigcup_i \tilde C_i$ and we will let $\E_n=\bigcup_{i>n} \tilde C_i$. Let $\delta_i: I \to \tilde C_i$ be given by $\delta_i(x) = \frac{1}{i}\bigl(\cos{(2\pi x)} - 1,\sin{(2\pi x)} \bigr)$, a loop that traverses $\tilde C_i$ once counterclockwise.
    
    Fix $D$ a countable (possibly finite) subset of a metric space $(X,d)$. Let $D= \{d_1, d_2, \ldots\}$ be any enumeration of $D$ and $C_i = \{d_i\}\times \tilde C_i$.  Let $\B X= \bigl(X\times \{{\bf 0}\} \bigr) \cup \bigl(\cup_{i} C_i\bigr)\subset X\times \E$, with the subspace topology.  Then, $\rho\bigl((x,s),(y,t)\bigr) = d(x, y)+|s-t|$ defines a metric on $X\times \E$, where $|\cdot|$ is the Euclidean metric in the plane.  We will assume that $\B X$ has the metric $\rho|_{\B X\times \B X}$. Let $\pi: \B X\to X$ be the projection to the first coordinate. We will call  $\B X$  a \emph{berbering of $X$ (relative to $D$)}.  If $D$ is a dense subset of $X$, we will call $\B X$ a \emph{well berbering of $X$ (relative to $D$).} Notice that $(X,d)$ is isometric to $(X\times \{{\bf 0}\}, \rho)$, so we will identify them when convenient. With this identification the projection map $\pi$ is a retraction.

    Given a berbering of $X$, let $\beta_i : I \ra \B X$ be a loop that traverses a fixed path in $X$ from $x_0$ to $d_i$, travels around $C_i$ once counterclockwise, and returns along the same path. When $X$ is simply connected, then $[\beta_i] \in \pi_1\bigl(\B X, (x_0, \mathbf{0}) \bigr)$ is independent of the path from $x_0$ to $d_i$.
    
\end{definition}

     A basis for the topology on $\mathbb{B}X$ can be defined as follows: A set $B$ is an element of our basis if $B\cap \bigl(X\times\{{\bf0}\}\bigr)$ is open in $X\times\{{\bf0}\}$, $B\cap C_i$ is open in $C_i$ for all $i$, and $B$ contains all but finitely many of the $C_i$'s that it intersects. The last condition is  equivalent to 
    \[\bigl|\{i\mid d_i\in B\text{ and }C_i\not\subset B\}\bigr|<\infty.\]
    It is an exercise to see that this topology agrees with the metric topology defined on $\mathbb {B}X$.
    


\section{General results}

We will repeatedly use the following theorem by Eda.
	
	\begin{theorem}[\cite{eda7}*{Theorem 1.2}] \label{Eda1DimThm}
		Let $X$ be a one-dimensional Peano continuum, $Y$ a one-dimensional metric space with $x \in X$ and $y \in Y$. For each homomorphism $\varphi : \pi_1(X, x) \rightarrow \pi_1(Y, y)$, there exists a continuous map $f : X \rightarrow Y$ and a path $\alpha$ from $f(x)$ to $y$ such that $ \hat\alpha \circ f_*=\varphi $.
	\end{theorem}

The following lemma gives a characterization of continuous maps into berberings similar in nature to the characterization of continuous maps into the Hawaiian earring given in \cite{cc1}*{Theorem 2.1}.

\begin{lemma}\label{lem: berbering continuous}
Suppose that $Z$ is locally connected. A function $f:Z \rightarrow \mathbb{B}X$ is continuous if and only if $Z_0=f^{-1}(X)$ is closed, for $k\in \N$, $Z_{k}=f^{-1}\bigr(C_{k} \backslash \{\pi(C_k)\}\bigl)$ is open, and $f|_{\overline{Z_{k}}}$ is continuous for all $k \in \mathbb{N}\cup\{0\}$.
\end{lemma}
\begin{proof}
    The ``only if" direction is immediate.  Recall that we have identified $X$ with $X\times \{{\bf0}\}$. Thus $\pi(C_k) = d_k$, the $k$-element of the set fixed in the construction of $\B X$. 
    We will first show that $\overline {Z_k}\backslash Z_k \subset f^{-1}(d_k)$.  Since $f|_{\overline{Z_k}}$ is continuous,  $f(\overline {Z_k})\subset \overline{C_{k} \backslash \{d_{k}\}}= C_k$, which implies that $f(\overline {Z_k}\backslash Z_k)\subset C_k\backslash  \bigl(C_{k} \backslash \{(d_{k},\mathbf{0})\}\bigr) = \bigl\{(d_{k},\mathbf{0})\bigr\}$.  Thus $\overline {Z_k}\backslash Z_k \subset f^{-1}\bigl((d_k, {\bf0})\bigr)$.


    For $k>0$, $Z_k$ is open  and $f|_{\overline Z_k}$ is continuous, which implies that $f$ is continuous at every point in $Z_k$.  Thus we need only show that $f$ is continuous at points in $Z_0$. Fix $z \in Z_0$. Let $V = (U\times W)\cap \B X$ be a basic neighborhood of $f(z)$, i.e. $U$ is an open neighborhood of $\pi\bigl(f(z)\bigr)$ in $X$ and $W$ is a neighborhood of ${\bf0}$ in $\E$.   Then there exist finitely many closed sets $\tilde A_i\subset \tilde C_i$ such that $W = \E\backslash (\tilde A_1\cup \tilde A_2\cup \cdots\cup \tilde A_l)$.  Note this implies that ${\bf0}\not\in \tilde A_i$ for all $i$.  Let $A_i = \{d_i\}\times\tilde A_i$.

    Since $f|_{Z_0}$ is continuous, there exists an open neighborhood $O'$  of $z$ such that $O'\cap Z_0 = f^{-1}(V)\cap Z_0$.  Since $Z$ is locally connected, we can choose a connected open neighborhood $O$ of $z$ contained in $O'$.  If $O\cap Z_k \neq\emptyset$ and $O\cap f^{-1}\bigl((d_k, {\bf0})\bigr)=\emptyset$, then $O\cap Z_k$ and $O\cap (Z\backslash \overline{Z_k})$ is an open separation of $O$.  Thus if $O\cap Z_k \neq\emptyset$, then $(d_k, {\bf0})\in V$ and $d_k\in U$.  Therefore $f(O) \subset (U\times \E)\cap \B X$.

    Since $f|_{\overline{Z_i}}$ is continuous, $\bigl(f|_{\overline{Z_i}}\bigr)^{-1}( A_i) = f^{-1}( A_i)$ is closed and does not contain $z$.  Then $O\backslash f^{-1}\bigl( A_1\cup A_2\cup \cdots \cup  A_l \bigr)$ is an open neighborhood of $z$ which maps into $V$.   Since $V$ was an arbitrary basic neighborhood of $f(z)$, $f$ is continuous at $z$ and, hence $f$ is continuous.
\end{proof}

We now provide an example to demonstrate why local connectivity is required for Lemma \ref{lem: berbering continuous}.

\begin{example}
    Let  $D= \bigl\{\frac1k\mid k\in \N\bigr\}\cup \bigl\{ 1-\frac1k \mid k \in \N \bigr\}\subset I $ and fix an ordering $\{d_1, d_2, \cdots\}$ of $D$. Let  $\mathbb{B}I$ be the corresponding berbering of $I$.  Let $Z=\bigl\{(\frac12, 0)\bigr\} \cup  \bigl([0,1] \times \{\frac{1}{k}\mid k\in \N\}\bigr)$ as a subspace of $\mathbb{R}^{2}$. Suppose that $f:Z \rightarrow \B I$ is defined by $f|_{[0,1] \times \bigl\{\frac1{k}\bigr\}}\bigl(t,\frac1{k}\bigr)=\bigl(d_{k}, \delta_{k}(t)\bigr)$,  and $f\bigl((\frac12,0)\bigr)=\bigl(0, {\bf0}\bigr)\in \B I$.

    Then, for $k\in\N$, we have $Z_{k}=f^{-1}\bigl(C_k \backslash \bigl\{(\frac1k,{\bf0})\bigr\}\bigr)=(0,1) \times \{\frac{1}{k}\}$ which is open in Z and $f|_{\overline{Z_{k}}}$ is continuous.   Furthermore, $Z_0=f^{-1}\bigl(I \times\{{\bf0}\}\bigr)=\{(\frac12,0)\} \cup  \{(0,\frac{1}{k}),(1,\frac{1}{k})\mid k\in \N\}$ is a closed discrete subset of $Z$ and thus $f|_{Z_0}$ is continuous.

    Notice that $\bigl((\frac12, \frac1k)\bigr)$ is a convergent sequence, but $\bigl(f(\frac12, \frac1k)\bigr)$  cannot be a convergent sequence since it contains subsequences conveging to $(0,{\bf0})$ and $(1,{\bf0})$.  Thus $f$ is not continuous.
\end{example}

    \begin{lemma}\label{lem: homotopy type of well berberings}
        All well berberings of a given Peano continuum have the same homotopy type.
    \end{lemma}
    
    \begin{proof}
    
        Let $X$ be a Peano continuum, and $\mathbb{B}X$ and $\mathbb{B}'X$ be two well berberings of $X$. Let $D=\{d_i\}$ and $D'=\{d_i'\}$ be the countable dense subsets of $X$ used to construct $\B X$ and $\B'X$ respectively. We begin by constructing a bijection between $D$ and $D'$, which will be used to construct homotopy equivalences $f:\mathbb{B}X\rightarrow \mathbb{B}'X$ and $g:\mathbb{B}'X\rightarrow \mathbb{B}X$.  

        For each $i\in\N$, let $\mathcal{U}_i$ be a finite open cover of $X$ by path-connected sets with  $\mesh(\mathcal U_i)\leq \frac{1}{i}$. Let $\{U_i\}$ be an enumeration of the elements of $\bigcup \mathcal{U}_k$. Then for each $i\in\N$, choose $n_i$ such that $d_{n_i}$ is the element of $(U_i\cap D)\backslash \{d_{n_1},\ldots,d_{n_{i-1}}\}$ with minimal index.  (This set is non-empty, since $U_i$ is connected and $D\cap U_i$ is dense in $U_i$.)  We may similarly define $d'_{m_i}$. Then $d_{n_i}\leftrightarrow d'_{m_i}$ is a bijection between $D$ and $D'$ such that $d(d_{n_i}, d'_{m_i})\leq \frac1i$.

        For each $i$, let $\alpha_i$ be a path between $d_{n_i}$ and $d'_{m_i}$ in $U_i$. We can now define our map $f$. Let $f|_{X\times\{{\bf0}\}}$ be the identity map.  For each $i$ and each $y\in \tilde C_{n_i}$, there exists a $t\in[0,1]$ such that $\delta_{n_i}(t) =y$, and this $t$ is unique if $y\neq {\bf0}$.   Then we can define 

        \[ f\bigl(d_{n_i}, \delta_{n_i}(t)\bigr) = \begin{cases} \alpha_i(4t) &\text{ for } t\in[0,\frac14],\\
        \bigl(d_{m_i}',\delta_{m_i}(2t-\frac12)\bigr) &\text{ for } t\in[\frac14,\frac34], \\
        \overline\alpha_i(4t-3) &\text{ for } t\in[\frac34,1].\end{cases}\]

    It is an exercise to see that this gives a well-defined map $f: \B X\to \B'X$.  Notice that $f$ maps each circle $\{d_{n_i}\}\times \tilde C_{n_i}$ to a loop in  $\B'X$ that walks along $\alpha_{i}$, goes around the circle $\{d_{m_i}'\}\times \tilde C_{m_i}$, and then returns along the path $\overline \alpha_i$.  Thus Lemma \ref{lem: berbering continuous} can be used to show that $f$ is continuous.
    
    We can define the map $g:\B'X\rightarrow \B X$ similarly, i.e. $g$ maps each circle $\{d_{m_i}'\}\times \tilde C_{m_i}$ to a loop in  $\B X$ that walks along $\overline\alpha_{i}$, goes around the circle $\{d_{n_i}\}\times \tilde C_{n_i}$, and then returns along the path $\alpha_i$.  Then $(f\circ g)|_{\{d_{m_i}'\}\times \tilde C_{m_i}}$ and $(g\circ f)|_{\{d_{n_i}\}\times \tilde C_{n_i}}$ are homotopic to the corresponding identity map  by homotopies whose images lie in $f\bigl(\{d_{m_i}'\}\times \tilde C_{m_i}\bigr)$ and $g\bigl(\{d_{n_i}\}\times \tilde C_{n_i}\bigr)$, respectively.  Then Lemma \ref{lem: berbering continuous} can again be used to combine these homotopies to show that $f\circ g$ and $g\circ f$ are homotopic to the identity maps on their respective domains.
    \end{proof}

\begin{remark} 
   \emph{While all well berberings of a Peano continuum have the same homotopy type, they are not all homeomorphic.} For a counterexample, consider the case when $X$ is the cross in $\mathbb{R}^2$ given by $X=\{(x,y)\mid x=0 \text{ or }y=0, |x|\leq 1,|y|\leq 1\}$. Then any berbering of $X$ with a circle attached at the origin cannot be homeomorphic to a berbering of $X$ without a circle attached at the origin, since the former can be separated into five components by removing a single point and the latter cannot.
\end{remark}

\begin{remark} 
  \emph{For berberings which are not well berberings, the homotopy type can depend on the choice of $D$.}  Consider the case when $X=I$  and $ D = \{1/n\mid n\in \N\}\subset I$ and $D'= \{1/n, 1-1/n\mid n\in\N\}\subset I$ are two countable choices for the construction.  Then the corresponding berberings $\B I$ and $\B'I$ are not homotopy equivalent, since $\B I$ is homotopy equivalent to $\E$ and $\B'I$ is homotopy equivalent to two Hawaiian earrings joined by an arc.  Thus for arbitrary berberings the homotopy type of the berbering can depend on the choice of $D$.
\end{remark}

    We conclude this section with three more technical lemmas that will be useful in Section \ref{sec: one-dimensional cores}. 
    
	\begin{lemma}[\cite{Kent2021}*{Lemma 2.8}]\label{Kent2021Lemma}Let $f:I \times I\rightarrow X$ be a function into a metric space $X$ such that $f|_{I\times\{0,1\}}$ is continuous. Let  $\big\{(a_i,b_i)\mid i\in \mathbb N\big\}$ be a sequence of disjoint open intervals in $I$ such that $\diam(f([a_i,b_i]\times I))$ converges to 0. Suppose that $f$ is constant on $\{t\}\times I$ for $t\notin \cup_i(a_i,b_i)$ and $f$ is continuous on each $[a_i,b_i]\times I$. Then $f$ is continuous.
	\end{lemma}

    \begin{lemma}\label{weakly reduced}For any path $f:I\to \B X$, there is a path $g:I\to \B X$ such that $g$ is injective on components of $g^{-1}(\B X\backslash X)$ and $g\simeq f$. Such a map $g$ is called ``weakly reduced".
    \end{lemma}

    \begin{proof}

        We define the map $g: I\to \B X$ such that $g|_{[a,b]}$ is a reduced representative of $f|_{[a,b]}$ for each component $(a,b)$ of $f^{-1}(\B X\backslash X)$ and $g|_{f^{-1}(X)} = f|_{f^{-1}(X)}$.  Since $f$ can only essentially traverse $C_i$ finitely many times for each $i$, $g^{-1}(C_i\backslash \{d_i\})$ only has finitely many components. By Lemma \ref{lem: berbering continuous}, $g$ is continuous.

        
       Define $H:I\times I\to \B X$ by  $H(t,0)=f(t)$, $H(t,1)=g(t)$, $H(t,s) = f(t)$ for all $t\in f^{-1}(X) $, and, for any component $(a,b)$ of $f^{-1}(\B X\backslash X)$, we let $H|_{[a,b]\times I}$ be a homotopy rel endpoints between $f|_{[a,b]}$ and $g|_{[a,b]}$ lying in $f([a,b])$. Since $f$ and $g$ agree on $f^{-1}(X)$, this is a well-defined map. Since $f^{-1}(\B X\backslash X)$ is open, $f^{-1}(\B X\backslash X)$ is a countable union of disjoint open intervals.  We can then fix any order $\big\{(a_i, b_i)\mid i\in \mathbb N\big\}$ of these intervals. (Since $|b_i-a_i|$ must converge to $0$, it is an exercise to see that $\diam(f([a_i,b_i]\times I))$ converges to 0.) We then appeal to Lemma \ref{Kent2021Lemma} to show that $H$ is continuous. By construction, $g$ is injective on components of $g^{-1}(\B X\backslash X)$, which concludes the proof.
    \end{proof}
    \begin{lemma}\label{uniformly locally simply connected}
        For any compact locally simply connected space $X$ and any $\epsilon>0$, there exists a $\delta>0$ such that all loops in $X$ with diameter less than $\delta$ have nullhomotopies with diameter less than $\epsilon$.
    \end{lemma}
    \begin{proof}
        Since $X$ is locally simply connected and compact, we can find a finite cover of $X$ by simply connected open sets with mesh less than $\epsilon$. Setting $\delta$ to be a Lebesgue number of this finite cover concludes the proof.
    \end{proof}

	
\section{One-Dimensional Cores of Locally Simply Connected Peano Continua}\label{sec: one-dimensional cores}

    The fundamental group of a CW complex is always the quotient of the fundamental group of its one-skeleton.  Since one-skeletons of CW complexes have free fundamental groups, the one-skeleton can be viewed as giving an alphabet for the fundamental group of the whole CW complex.  This provides opportunities to apply many of the techniques of combinatorial and geometric group theory when studying CW complexes. One could ask to what extent this extends to more complicated spaces, which leads to Question \ref{quest: weak one-skeleton}.

    By considering a well berbering $\B \mathbb D^2$ of the unit disc $\mathbb D^2$ in the plane, one can see that there is no hope for $Y$ to be a subspace of $X$ and still be one-dimensional.  Roughly speaking, one can think of $Y$ as a weak ``one-skeleton" of $X$.  The question has a straightforward answer for semi-locally simply connected Peano continua. 

\begin{theorem}\label{thm: semi-locally simply connected}
  Let $X$ be a semi-locally simply connected Peano continuum. Then $\pi_1(X,x_0)$ is finitely generated. Hence there exists a finite one-dimensional simplicial complex $Y$ and a  continuous map $f:(Y,y_0)\to (X,x_0)$ that induces a surjective homomorphism of fundamental groups.
\end{theorem}

    The finitely generated conclusion of Theorem \ref{thm: semi-locally simply connected} was proved by Shelah in \cite{Shelah1988} and Pawlikowski  in \cite{Pawlikowski1998}.  Cannon and Conner give another proof in \cite[Lemma 7.7]{cc3}.  For the second conclusion, one simply takes $Y$ to be a finite bouquet of circles and maps each circle to a representative of one of the generators of $\pi_1(X,x_0)$.  Here we will give a positive answer to Question \ref{quest: weak one-skeleton} for berberings of nice Peano continua.


\begin{theorem}\label{ShogoMainTheorem}
    For any simply connected, locally simply connected Peano continuum $X$, there exists a berbering $\B I$ of $I$ and a continuous map $f:\B I\rightarrow \mathbb{B}X$ such that the induced homomorphism $f_*:\pi_1(\B I,y_0)\rightarrow \pi_1(\mathbb{B}X,x_0)$ is surjective.
\end{theorem}
	
	The proof begins by defining a particular space filling curve $s:I\rightarrow X$. 
    
    \begin{definition}[Integer sequences]\label{binarysequences} If $\zeta=(a_1,\ldots,a_k)\in \bigr(\N\cup\{0\}\bigr)^k$ and  $j\in \N\cup\{0\}$, denote $(a_1,\ldots, a_k, j)\in \bigr(\N\cup\{0\}\bigr)^{k+1}$ by $(\zeta,j)$.  We will denote the length of $\zeta = (a_1,\ldots,a_k)$ by $|\zeta| = k$.  To simplify the initial step of our inductive construction, we will also let $(\emptyset, i) = (i)$.
    \end{definition}


\begin{proposition}\label{V zeta Prop}
    Let $X$ be a Peano continuum, $V_\emptyset = [0,1]$, and $A_0= \{\emptyset\} = \N^0$.  Then there exists a surjective function $s: I \to X$ and, for each $k\in \N$, there exists a finite set $A_k\subset \N^k$, and $\{V_\zeta\mid \zeta \in A_k\}$  such that 

    \begin{enumerate}
        \item each $V_\zeta$ is an open interval with length at most $\frac{1}{3^k}$, \label{length of V is small}
        \item for distinct $\zeta,\zeta'\in A_k$, $\overline V_\zeta \cap \overline V_{\zeta'}=\emptyset$,
        \item if $(\zeta, j) \in A_{k}$, then $\zeta\in A_{k-1}$ and $V_{(\zeta,j)}\subset V_\zeta$, and
         \item $\big\{\int\big(s(\overline V_{(\zeta, j)})\big)\mid (\zeta, j)\in A_{k}\big\}$ is an open cover of $s(\overline 
         V_{\zeta})$ with mesh at most $\frac1{k}$.
    \end{enumerate}
    Furthermore, for each $\zeta\in \cup A_k$, there exists an open cover $\mathcal{U}_\zeta=\{U_{(\zeta,j)}\mid (\zeta,j)\in A_{k+1}\}$ of $s(\overline V_\zeta)$ with $\mesh(\mathcal{U}_\zeta)\leq\frac{1}{k+1}$. Finally, $U_{\zeta}\subset s(\overline V_\zeta)$ for all $\zeta\in \cup A_k$.

\end{proposition}

\begin{proof}

    Let $s_0:I\rightarrow X$ be any surjective map.  Let $\mathcal{W}_\emptyset$ be a finite cover of $X$ by path-connected open sets with $\mesh{(\mathcal W_\emptyset)}\leq 1$.  Let $\U_\emptyset=\{U_{(j)}\mid 1\leq j\leq m\}$ be a finite open cover of $X$ by path-connected open sets such that the closure of each element of $\U_\emptyset$ is contained in an element of $\mathcal{W}_\emptyset$.  For each $U_{(j)}$, choose a $W_{(j)}\in \mathcal W_\emptyset$ such that $\overline U_{(j)}\subset W_{(j)}$. Notice that for each $j$, only finitely many components of $s_0^{-1}(W_{(j)})$ intersect $s_0^{-1}(U_{(j)})$.  Thus we can find an open set $N_{(j)}$ with finitely many components such that $s_0^{-1}(U_{(j)})\subset N_{(j)}\subset \overline N_{(j)}\subset s_0^{-1}(W_{(j)}) $.

     We will now define $f_{(j)}: I \to W_{(j)}$. Let $f_{(j)}|_{\overline N_{(j)}} = s_0|_{\overline N_{(j)}}$. Extend $f_{(j)}$ to a continuous function on the whole interval by sending each interval in $I\backslash N_{(j)}$ to a path in $W_{(j)}$.  (The intervals containing $0$ and $1$ can be sent to the constant path at their other endpoint.)  By our construction, we have that $U_{(j)}\subset\im(f_{(j)})\subset W_{(j)}$.

	We now define another surjective map $s_1:I\rightarrow X$. Let $\alpha_{(0)}$ be any path in $X$ from $s_0(0)$ to $f_{(1)}(0)$, and let $\alpha_{(m)}$ be any path from $f_{(m)}(1)$ to $s_0(1)$. For each $j\in\{1,\ldots,m-1\}$, let $\alpha_{(j)}$ be any path in $X$ from $f_{(j)}(1)$ to $f_{{(j+1)}}(0)$. We then define   
        \begin{align*}
        s_1 &=\alpha_{(0)}*f_{(1)}*\alpha_{(1)}*\cdots*f_{(m)}*\alpha_{(m)}\\
         & =
        \begin{cases}
           \alpha_{(j)}\bigl((2m+1)x-2j\bigr) & \text{for } x\in [\frac{2j}{2m+1},\frac{2j+1}{2m+1}],\\ 
           f_{(j)}\bigl((2m+1)x-{2j+1}\bigr) & \text{for } x\in [\frac{2j-1}{2m+1},\frac{2j}{2m+1}].
        \end{cases}
    \end{align*}

    
    
     For $j\in \{1,\ldots, m\}$, let $V_{(j)}=(\frac{2j-1}{2m+1},\frac{2j}{2m+1})$. Note here that the length of any $V_{(j)}$ is then at most $\frac{1}{3}$. We then have that $U_{(j)}\subset s_1(\overline V_{(j)})$. Finally, let $A_1=\{(1),...,(m)\}$.
	
	For each $k\in \mathbb{N}$, we will now recursively define sets of nonnegative integer sequences $A_{k}\subset (\mathbb{N}\cup \{0\})^{k}$, surjective maps $s_{k}:I \to X$, maps $f_\zeta:I\to s_{k}(\overline V_\zeta)$ for each $\zeta\in A_k$, disjoint open intervals $V_\zeta$, positive integers $m_\zeta$, and path-connected open covers $\mathcal{U}_\zeta=\{U_{(\zeta,j)}\mid 1\leq j\leq m_\zeta\}$ and $\mathcal{W}_\zeta$ of $s_{k}(\overline V_\zeta)$ such that, for each $\zeta\in A_k$
    \begin{enumerate} 
        \item $s_{k}|_{\overline V_\zeta}$ is a reparameterization of $f_\zeta$,
        \item $U_\zeta\subset s_{k}(\overline V_\zeta)=\im f_\zeta\subset W_\zeta$,
        \item $\mesh(\mathcal{W}_\zeta)\leq \frac{1}{k+1}$,
        \item\label{images of s's agree inside Vs} $s_k(\overline V_\zeta)=s_{k+1}(\overline V_\zeta)$, 
        \item  if $(\zeta, j) \in A_{k}$, then $\zeta\in A_{k-1}$ and $V_{(\zeta,j)}\subset V_\zeta$, \label{Vs are nested} and
        \item $s_k$ and $s_{k+1}$ agree on $I\backslash \cup_{\zeta\in A_k}V_\zeta$. \label{s's agree outside Vs}
    \end{enumerate}
    First, define $s_{k+1}|_{I\backslash (\cup_{\zeta\in A_k}V_\zeta)}=s_k|_{I\backslash (\cup_{\zeta\in A_k}V_\zeta)}$. We now must define $s_{k+1}|_{\overline V_\zeta}$ for each $\zeta\in A_k$.
    
    Let $\mathcal{W}_\zeta$ be a finite open cover of $s_k(\overline  V_\zeta)$ by path-connected open sets such that $\mesh(\mathcal{W}_\zeta)\leq \frac{1}{k+1}$. Let $\mathcal{U}_\zeta=\{U_{(\zeta,j)}\mid 1\leq j\leq m_\zeta\}$ be a finite open cover of $s_k(\overline V_\zeta)$ by path-connected open sets such that $\{\overline U_{(\zeta,j)}\mid U_{(\zeta,j)}\in \mathcal{U}_\zeta\}$ refines $\mathcal{W}_\zeta$. For each $j$, select $W_{(\zeta,j)}\in \mathcal{W}_\zeta$ to be an element containing $\overline U_{(\zeta,j)}$.
    
    From here, we follow similar steps used in the construction of $s_1$ to construct a surjective map $I\rightarrow s_k(\overline V_\zeta)$. We will then reparameterize this map to be a surjective map $\overline V_\zeta\rightarrow s_k(\overline V_\zeta)$, and we will define $s_{k+1}|_{\overline V_\zeta}$ to be this map.
    
    Recall that $s_k|_{\overline V_\zeta}$ is a reparameterization of $f_\zeta$. So for each $j\in\{1,\ldots, m_\zeta\}$, we note that only finitely many components of $f_\zeta^{-1}(W_{(\zeta,j)})$ intersect $f_\zeta^{-1}(U_{(\zeta,j)})$. So we can find an open set $N_{(\zeta,j)}$ with finitely many components such that $f_\zeta^{-1}(U_{(\zeta,j)})\subset N_{(\zeta,j)}\subset \overline N_{(\zeta,j)}\subset f^{-1}(W_{(\zeta,j)}).$ We then define $f_{(\zeta,j)}:I\rightarrow W_{(\zeta,j)}$ by $f_{(\zeta,j)}|_{\overline N_{(\zeta,j)}}=f_\zeta|_{\overline N_{(\zeta,j)}}$. This defines $f_{(\zeta,j)}$ on finitely many disjoint closed intervals in $I$. We then extend this to a continuous function on the whole interval by sending each interval in $I_\zeta\backslash N_{(\zeta,j)}$ to a path in $W_{(\zeta,j)}$. Once again, the intervals containing 0 and 1 can be sent to the constant path at their other endpoint.

    Finally, let $\alpha_{(\zeta,0)}$ be any path in $s_k(\overline V_\zeta)$ from $f_\zeta(0)$ to $f_{(\zeta,1)}(0)$, and let $\alpha_{(\zeta,m_\zeta)}$ be any path from $f_{(\zeta,m_\zeta)}(1)$ to $f_\zeta(1)$. For each $j\in\{1,\ldots,m_\zeta-1\}$, let $\alpha_{(\zeta,j)}$ be any path in $s_k(\overline V_\zeta)$ from $f_{(\zeta,j)}(1)$ to $f_{(\zeta,j+1)}(0)$. If $\overline V_\zeta=[a_\zeta,b_\zeta]$, then let us define $\Delta_\zeta=\frac{b_\zeta-a_\zeta}{2m_\zeta+1}$. Then we have
    \begin{align*}
        s_{k+1}|_{\overline V_\zeta} &=\alpha_{(\zeta,0)}*f_{(\zeta,1)}*\alpha_{(\zeta,1)}*f_{(\zeta,2)}*\ldots*\alpha_{(\zeta,m_\zeta-1)}*f_{(\zeta, m_\zeta)}*\alpha_{(\zeta,m_\zeta)}\\
         & =
        \begin{cases}
            \alpha_{(\zeta,j)}\big(\frac{1}{\Delta_\zeta}(x-a_\zeta)-2j\big) & \text{for }x\in [a_\zeta+2j\Delta_\zeta, a_\zeta+(2j+1)\Delta_\zeta],\\ 
           f_{(\zeta,j)}\big(\frac{1}{\Delta_\zeta}(x-a_\zeta)-(2j-1)\big) & \text{for }x\in [a_\zeta+(2j-1)\Delta_\zeta,a_\zeta+2j\Delta_\zeta].
        \end{cases}
    \end{align*}
	We define $V_{(\zeta,j)}=\big(a_\zeta+(2j-1)\Delta_\zeta,a_\zeta+2j\Delta_\zeta\big)$. The length of $V_{(\zeta,j)}$ is at most $\frac{1}{3}$ times the length of $V_\zeta$, which proves \eqref{length of V is small} in Proposition \ref{V zeta Prop}. Note that $U_{(\zeta,j)}\subset s_{k+1}(\overline V_{(\zeta,j)})$ for each $(\zeta,j)$. Finally, let $A_{k+1}=\cup_{\zeta\in A_k}\{(\zeta,1),\ldots,(\zeta,m_\zeta)\}$.
    
    We finish the proof with the following lemma.

	\begin{lemma}
		The sequence of maps $(s_n)$ is Cauchy with the uniform metric $\rho$. Hence  $s=\displaystyle\lim_{n\rightarrow\infty} s_n$ is a  continuous surjection. Furthermore, for each $n\in \mathbb{N}$ and each $\zeta\in A_n$, we have that $s(\overline V_\zeta)=s_n(\overline V_\zeta)$ and $U_\zeta\subset s(\overline V_\zeta)$.
	\end{lemma}
	\begin{proof}
		As a result of \eqref{Vs are nested} and \eqref{s's agree outside Vs}, for any $m>n\geq 1$, we have by induction that $s_m(x)=s_n(x)$ for all $x\notin\cup_{\zeta\in A_n}V_\zeta$. Furthermore, we will show by induction that $s_m(\overline V_\zeta)=s_n(\overline V_\zeta)$ for all $\zeta\in A_n$. Our base case is exactly \eqref{images of s's agree inside Vs}. If we assume that $s_{n+k}(\overline V_\zeta)=s_n(\overline V_\zeta)$ for some $k\in \mathbb{N}$, then note by \eqref{images of s's agree inside Vs} that $s_{n+k+1}(\overline V_{\zeta'})=s_{n+k}(\overline V_{\zeta'})$ for all $\zeta'\in A_{n+k}$, and $s_{n+k}$ and $s_{n+k+1}$ agree on $\overline V_\zeta\backslash \cup_{\zeta'\in A_{n+k}}V_{\zeta'}$ by \eqref{s's agree outside Vs}. Since $s_n(\overline V_\zeta)\subset W_\zeta$, and $\diam(W_\zeta)\leq \frac{1}{n}$, we have that $\rho(s_m(x),s_n(x))\leq\frac{1}{n}$ for all $x\in I$, concluding the proof that $(s_n)$ is Cauchy.

        Again by (\ref{images of s's agree inside Vs}), for any $\zeta\in A_n$ and any $m\geq n$, we have that $s_m(\overline V_\zeta)=s_n(\overline V_\zeta)$.  Thus $s(\overline V_\zeta)=s_n(\overline V_\zeta)$. In particular, $s(\overline V_\emptyset)=s_0(\overline V_\emptyset)=X$, so $s$ is surjective.  The last claim follows since  $U_\zeta\subset s_n(\overline V_\zeta)$.
	\end{proof}
        Since, for $\zeta\in A_n$,   $s(\overline V_\zeta)=s_n(\overline V_\zeta)$ and $\mathcal U_\zeta$ was chosen to be a cover of $s_n(\overline V_\zeta)$, we have that $\mathcal U_\zeta$ is a cover of $s(\overline V_\zeta)$. This completes the proof of Proposition \ref{V zeta Prop}.
        \end{proof}

	We now proceed with constructing the weak ``one-skeleton" $Y$ of $\mathbb{B}X$ as discussed following Question \ref{quest: weak one-skeleton}. 

    \begin{proof}[Proof of Theorem \ref{ShogoMainTheorem}]
    Let $D_X=\{d_1, d_2, \ldots\}$ be the points of $X$ used to construct $\B X$. Let $s:I\to X$ be the space filling curve of $X$ constructed in Proposition \ref{V zeta Prop}. We will use the notation established in that proposition.  Let $D_I$ consist of one point from $s^{-1}(d_i)\cap \overline V_\zeta$ for each $d_i\in D_X$ and each $\zeta\in A_i$ such that the intersection is non-empty.  Let $\B I$ be the berbering of $I$ relative to $D_I$.
    
	
	We now define a map $f:\B I\rightarrow \mathbb{B}X$. Let $f|_I=s$. For each circle $C$ in $\B I$ based at a point in $s^{-1}(d_i)$, we define $f$ to be a homeomorphism from $C\subset \B I$ to $C_{i}\subset \mathbb{B}X$.  Note that our construction ensures that, for each $i$, only finitely many circles in $\B I$ will be based at $s^{-1}(d_i)$. Then Lemma \ref{lem: berbering continuous} implies that $f$ is continuous.

	Let $y_0\in I$ and $x_0 = f(y_0)$.  For an integer sequence $\xi = (n_1, \ldots, n_k)\in  (\mathbb{N}\cup\{0\})^k$,  let $\xi^* = (n_1, \ldots, n_k +1)$. Let $\pi_X, \pi_I$ denote the berbering projection maps $\mathbb{B}X\to X, \B I\to I$ respectively.  We are now well equipped to begin the proof that $f$ induces a surjective homomorphism $f_*:\pi_1(\B I,y_0)\rightarrow \pi_1(\mathbb{B}X,x_0)$. 
	
	 We begin by showing that for any loop $g$ in $\mathbb{B}X$, there exists a loop $p$ in $\B I$ such that the loop $f\circ p$ goes around the same circles in $\mathbb{B}X$ in the same order as $g$. We will then have to show that $f\circ p$ and $g$ are in fact path homotopic in $\mathbb{B}X$.
	
	Let $g:I\rightarrow \mathbb{B}X$ be any loop. By Lemma \ref{weakly reduced}, without loss of generality, we may assume $g$ is weakly reduced. We start by constructing a reparameterization $h$ of $g$.
    
    Consider the set $Q=g^{-1}(\mathbb{B}X\backslash X)$. Let $h|_{I\backslash Q}=g|_{I\backslash Q}$. Let $K$ be the closure of a component of $Q$. We define the following map $\phi:I\rightarrow I$ on $K$ as follows, where $K=[a,b]$
	\[\phi|_K(x)=
	\begin{cases}
		a, & \text{if }x\in[a,\frac{3a+b}{4}],\\
		2x-\frac{a+b}{2}, & \text{if }x\in[\frac{3a+b}{4},\frac{a+3b}{4}],\\
		b, & \text{if }x\in[\frac{a+3b}{4},b].\\
	\end{cases}\]
    
	Let $\phi(x)=x$ for all other $x$. Then $\phi$ is continuous because it is a monotone surjective map. We then define $h=g\circ \phi$. By construction, $h$ is also weakly reduced. Since $h$ is a reparameterization of $g$, it suffices to show that there is a loop $p$ in $\B I$ such that $f\circ p$ is path homotopic to $h$.
    
    Take the components of the open sets of the form $h^{-1}\big(\pi_X^{-1}(U_{(j)})\big)$ to be an open covering of $I$. Take a minimal finite subcovering of this open covering, which we will denote by $\{I_{(i)}\mid 1\leq i\leq n\}$. By properties of the interval, we may assume that we ordered the collection in the natural way, i.e.  $0\in I_{(1)}$ and $I_{(i)}$ has a nonempty intersection with $I_{(j)}$ if and only if $j\in\{i-1, i, i+1\}$.

	%
	Let $\omega=h^{-1}(\B X\backslash X)$. Select a point $b_{(i)}\in (I_{(i)}\cap I_{(i+1)})\backslash \overline\omega$ for each $i\in\{1,\ldots,n-1\}$. This intersection is nonempty because each component of $\omega$ that intersects $I_{(i)}\cap I_{(i+1)}$ is entirely contained in $I_{(i)}\cap I_{(i+1)}$, and if $I_{(i)}\cap I_{(i+1)}$ contains a component of $\omega$, then it must also contain some nondegenerate closed interval mapping to the basepoint of some circle in $\B I$ by the construction of $\phi$. Define $b_{(0)}=0$ and $b_{(n)}=1$. Define $B_1=\{(0),\ldots, (n-1)\}$. Then we have a collection of closed intervals of the form $[b_{(i)},b_{(i+1)}]\subset I_{(i+1)}$ for each $i\in\{0,\ldots,n-1\}$. Thus, we can define a map $\sigma:B_1\to A_1$ such that
	\[\sigma\big((i)\big)=(j)\quad\text{ implies  }\quad(b_{(i)},b_{(i+1)})\subset I_{(i)}\subset g^{-1}\big(\pi_X^{-1}(U_{(j)})\big).\]
	We now inductively define $B_k\subset (\N\cup\{0\})^k$ and points $b_\zeta,b_{\zeta^*}\in I\backslash \overline\omega$ for each $\zeta\in B_k$, and we extend $\sigma$ to a map $\cup B_k\to \cup A_k$ such that $\sigma(B_k)\subset A_k$ and
    \[\sigma(\xi)=\zeta\quad \text{ implies }\quad(b_\xi,b_{\xi^*})\subset g^{-1}\big(\pi_X^{-1}(U_\zeta)\big).\]
	Starting with $k=1$, take each interval of the form $[b_{\xi},b_{\xi^*}]$ where $\xi\in B_k,$ and let the components of the finitely many open sets $h^{-1}\big(\pi_X^{-1}(U_{(\sigma(\xi),j)})\big)$ be an open cover of $[b_{\xi},b_{\xi^*}]$. Take a minimal finite subcover $\{I_{(\xi,i)}\mid 1\leq i\leq n_\xi\},$ and once again order these sets in the natural way. Select a  point $b_{(\xi,i)}\in (I_{(\xi,i)}\cap I_{(\xi,i+1)})\backslash \overline{\omega}$ for each $i\in\{1,\ldots n_\xi-1\}$.
    
	Let $b_{(\xi,0)}=b_{\xi}$ and $b_{(\xi,n_\xi)}=b_{\xi^*}$. Define $B_{k+1}=\cup_{\xi\in B_{k}}\{(\xi,0),\ldots,(\xi,n_\xi-1)\}$.
	Finally, using the definition of $\sigma:B_k\to A_k$, we extend the domain of $\sigma$ to $B_{k+1}$ by
	\[\sigma(\xi,i)=\big(\sigma(\xi),j\big)\quad\text{ implies }\quad(b_{(\xi,i)},b_{(\xi,i+1)})\subset I_{(\zeta,i)}\subset h^{-1}\big(\pi_X^{-1}(U_{\sigma(\xi),j})\big).\]
	
	We now define the loop $p:I\rightarrow \B I$. Let $K$ be the closure of an arbitrary component of $\omega$. We define $p$ on $K$ as follows: Let $i$ be the number such that the circle $C_i$ in $\mathbb{B}X$ contains $h(K)$. Then let $\xi\in B_i$ be such that $K\subset (b_\xi,b_{\xi^*})$. Then by the construction of $\B I$, there is a single circle in $\B I$ in $\pi_I^{-1}(\overline V_{\sigma(\xi)})$, which we will denote by $C_K$, such that $f$ acts as a homeomorphism between $C_K$ and $C_i$. Then we define
	\[p|_{K}=(f|_{C_K}^{-1}\circ h)|_{K}.\]
	
	
	So far, we have only defined $p$ on the closures of the components of $\omega$. Note that $p|_\omega$ is continuous, because on each component of $\omega$, we have that $p$ is just the composition of a homeomorphism with $h$. Since $\B X$ is a complete metric space, if we can show that $p$ is uniformly continuous on $\omega$, then there exists a unique continuous extension of $p$ to $\overline \omega$.
    \begin{proposition}
        The map $p$ is uniformly continuous on $\omega$.
    \end{proposition}
    \begin{proof}
    Fix any $\epsilon>0$. Since $f$ and $h$ are uniformly continuous, we know that we can find a $\delta_1>0$ such that if $d(y_1,y_2)<\delta_1$ and $y_1$ and $y_2$ lie in the same component of $\omega$, then $d\big(p(y_1),p(y_2)\big)<\epsilon$.
    
    Now let us assume that $y_1$ and $y_2$ lie in different components of $\omega$, and $d(y_1,y_2)<\delta_2$ for some $\delta_2>0$. Since there are only finitely many components of $\omega$ mapping into large circles in $\B X$, and each component of $\omega$ has a positive distance from the rest of $\omega$, we know that we can uniformly bound $d\big(p(y_i),\pi_I\big(p(y_i)\big)\big)$ for $i\in\{1,2\}$ by choosing $\delta_2$ sufficiently small. Similarly, recall that each $b_\zeta$ for any $\zeta\in B_K$ has a neighborhood disjoint from $\omega$. Thus, for any $k\in\mathbb{N}$, we can choose $\delta_2$ sufficiently small to ensure that $y_1,y_2\in(b_\zeta,b_{\zeta^*})$ for some $\zeta\in B_k$. This implies that $p(y_1),p(y_2)\in \pi_I^{-1}(\overline V_{\sigma(\zeta)})$, and since $\diam(\overline V_{\sigma(\zeta)})\rightarrow 0$ by \eqref{length of V is small} in Proposition \ref{V zeta Prop}, we have that we can uniformly bound $d\big(\pi_I\big(p(y_1)\big),\pi_I\big(p(y_2)\big)\big)$. By the triangle inequality, this implies that there exists some $\delta_2>0$ such that if $d(y_1,y_2)<\delta_2$ and $y_1$ and $y_2$ are in different components of $\omega$, then $d\big(p(y_1),p(y_2)\big)<\epsilon$.
    \end{proof}

    We will now extend the domain of $p$ to all of $I$ in such a way that $p^{-1}(\B I\backslash I)\subset \omega$. Note that $p(\partial \omega)\subset I\subset \B I$, because if $y\in \partial \omega$ then any neighborhood of $y$ contains points in $\omega$ that map arbitrarily close to $I$. Since $\partial \omega$ is closed, by the Tietze extension theorem, we can extend $p|_{\partial \omega}$ to a continuous function from all of $I\backslash \omega$ into $I\subset \B I$.
	
	Thus, we can continuously define $p$ on $\overline\omega$ and on $I\backslash \int(\omega)$ and both definitions agree on $\partial \omega$. By the pasting lemma, $p:I\to \B I$ is continuous.
	
	From here, we wish to show that the map $f\circ p$ is homotopic to $h$. We will appeal to Lemma \ref{Kent2021Lemma}.
	
	Let $H(t,0)=(f\circ p)(t)$ and $H(t,1)=h(t)$. Define the sequence $(a_i,b_i)$ to be the components of the complement of $\overline\omega$ in any order. We define $H$ to be constant on $\{t\}\times I$ for $t\notin\cup_i(a_i,b_i)$. In order to be able to do this, we must have that $f\circ p$ and $h$ agree for all $t\notin\cup_i(a_i,b_i)$, or rather that $f\circ p$ and $h$ agree in $\overline\omega$. We know that this is the case because $f\circ p$ and $h$ agree in $\omega$ by the definition of $p$ on components of $\omega$, and thus by continuity, they must agree on $\overline\omega$.
    
    We must show that we can construct $H$ in such a way that $\diam\bigl(H([a_i,b_i]\times I)\bigr)$ converges to 0. The boundary of each $[a_i,b_i]\times I$ rectangle consists of two sides that map to constant paths in $\mathbb{B}X$, and two sides that map to paths between the same two points in $\B X$. Note that since $f\circ p$ and $h$ are themselves uniformly continuous, we know that $\diam\bigl((f\circ p)([a_i,b_i])\bigr)$ and $\diam\bigl(h([a_i,b_i])\bigr)$ must both converge to 0. By Lemma \ref{uniformly locally simply connected} we can find nullhomotopies for $H\bigl(\partial([a_i,b_i]\times I)\bigr)$ with diameters that converge to 0, so define $H|_{[a_i,b_i]\times I}$ to be such a nullhomotopy for each $i$.
	
	Thus, by Lemma \ref{Kent2021Lemma}, $H$ is a continuous path homotopy between $h$ and $f\circ p$. This implies that for any loop $g:I\rightarrow \mathbb{B}X$, there exists a loop $p:I\rightarrow \B I$ such that $f\circ p\simeq g$, so $f_*([p])=[g]$. Therefore, $f_*:\pi_1(\B I,y_0)\rightarrow\pi_1(\mathbb{B}X,x_0)$ is surjective.
    \end{proof}

\begin{remark}
    In general, the induced homomorphism $f_*:\pi_1(\mathbb{B}I, y_0)\to \pi_1(\mathbb{B}X,x_0)$ constructed in the proof of Theorem \ref{ShogoMainTheorem} will not be injective. The construction often requires $f$ to   send multiple attached circles in $\mathbb{B}I$ to the same attached circle in $\mathbb{B}X$.

    For example, if $Y$ is any finite simplicial tree which is not homeomorphic to an interval and $\mathbb BY$ is a well berbering  of $Y$, then there is no berbering of $I$ such that $\pi_1(\mathbb{B}I, t_0)$ is isomorphic to $\pi_1(\mathbb{B}Y,Y_0)$.  (One-dimensional Peano continua with isomorphic fundamental groups are homotopy equivalent \cite{eda7} and the homeomorphism type of the wild set of a one-dimensional Peano continuum is a homotopy invariant, see \cite{BrazasFischer2020}.)  So the surjective homomorphism $f_*$ constructed by Theorem \ref{ShogoMainTheorem} must have a kernel.
\end{remark}

\section{From Berbered Spaces into the Hawaiian Earring}

\begin{definition}
    Given a space $X$ and an open cover $\mathcal{U}$, we define the \emph{Spanier group relative to $\mathcal{U}$}, see \cite{SpanierAT}*{Chaper 2-Section 5}, to be the subgroup of $\pi_1(X, x_0)$ generated by all homotopy classes with a representative that can be written as $ \gamma * \alpha * \overline{\gamma} $, where $\gamma$ is a path starting at $x_0$ and $\im \alpha$ is contained in an element of $\mathcal{U}$. We will denote this group by $\pi_1(X, \mathcal{U})$.
\end{definition}


As noted in the introduction, classifying when homomorphisms between fundamental groups are induced by continuous functions is a difficult problem when not considering CW-complexes. Here we will show another setting where homomorphisms between fundamental groups are induced by continuous functions. We will prove a partial converse to Theorem 3.4 in \cite{Eda2021}, which states that any homomorphism from the fundamental group of the Hawaiian Earring to that of a berbered, simply connected, locally simply connected Peano continuum is induced by a continuous function up to conjugation. We show that, given an additional condition on the homomorphism, all such homomorphisms from the fundamental group of a berbered, simply connected, locally simply connected Peano continuum to that of the Hawaiian Earring are induced by a continuous function up to conjugation.

Specifically, we prove the following theorem:
    
\begin{theorem}\label{centralTheoremAdam} 
    Let $X$ be a simply connected and locally simply connected Peano continuum and $x_0\in X$. For every homomorphism $\varphi : \pi_1 (\B X, x_0 ) \rightarrow \pi_1 (\E , \mathbf{0})$ such that $X = W_\varphi(X)$, there exists a continuous function $f: (\B X, x_0) \rightarrow (\E , \mathbf{0})$ and a loop $\alpha: I \rightarrow \E$ such that $\hat{\alpha} \circ f_* = \varphi$. Furthermore, $\alpha$ is unique up to homotopy.
\end{theorem}
	

We begin with a series of lemmas that will facilitate our proof of Theorem $\ref{centralTheoremAdam}$.

\begin{lemma} \label{collapsegwild}
    Let $X$ and $Y$ be metric spaces. Suppose $g: (X, x_0) \rightarrow \bigl(Y, g(x_0)\bigr)$ is continuous and $x \in W_{g_*}(X)$. Then $g(x) \in W(Y)$.
    
\end{lemma}
    
\begin{proof}
    Since $x \in  W_{g_*}(X)$, there exists a null sequence of loops $\alpha_n$ such that $g_*\bigl([\overline{\gamma_n}*\alpha_n*\gamma_n]\bigr)$ is non-trivial for all $n$, where $\gamma_n$ is a path from $\alpha_n(0) $ to $x_0$.  Then $g\circ \alpha_n$ is a null sequence of loops converging to $g(x)$ such that $(\overline{g\circ\gamma_n})*(g\circ\alpha_n)*(g\circ\gamma_n)$ is essential.
\end{proof}

\begin{lemma} \label{nontrivialHomomorphismSendsSomeCircleNontrivially}
    Let $X$ be a simply connected, locally simply connected Peano continuum. If $f_*: \pi_1(\E) \ra \pi_1(\B X)$ is nontrivial, then there exists $k \in \N$ such that $f_*([\delta_k]) \neq 1$.
\end{lemma}

    \begin{proof}
        Let a map $f: \E \ra \B X$ be given such that $f_*: \pi_1(\E) \ra \pi_1(\B X)$ is nontrivial. Let $r: \B X \ra \E$ be the projection to the second coordinate. By \cite[Theorem 3.2]{Eda2021}, $r_*$ is injective. Thus $r_* \circ f_*$ is nontrivial. 

        
        Recall that, as shown in \cite{CurtisFort59}, $\E$ is shape injective, so non-trivial elements are non-trivial in some finite approximation. Also note that free groups are n-slender, as originally shown by Higman in \cite{Hig} and stated in more modern terminology by Eda in \cite{Eda92} as Corollary 3.7. 
        
        Since the composition $r \circ f$ from $\E$ to $\E$ induces a nontrivial homomorphism, these two properties guarantee that there is a $k\in \N$ such that $r_* \circ f_*([\delta_k]) \neq 1$. Thus $f_*([\delta_k]) \neq 1$. 
    \end{proof}
	
	\begin{lemma} \label{denseArc}
		Let $X$ be a path-connected, locally path-connected, complete metric space and $C$ be a dense subset of $X$. Then for every $x,y \in X$, there exists a path $\gamma$ from $x$ to $y$ such that $\gamma^{-1}(C)$ contains a countable dense subset of $(0,1)$.
	\end{lemma}
	\begin{proof}
		Let $\{d_1, d_2, \ldots \}$ be an enumeration of the dyadic rationals in $(0,1)$. Fix a path $\gamma_1: (I, 0, 1) \rightarrow (X, x, y)$.
		
		We will now inductively define a Cauchy sequence of paths $\gamma_k$ from $x$ to $y$ such that $\gamma_k\bigl(\{d_1, \ldots, d_{k-1}\}\bigr)\subset C$. Notice that $\gamma_1$ vacuously satisfies this condition. Suppose that, for all $l<k$, we have defined paths $\gamma_{l}$  from $x$ to $y$ such that $\gamma_l\bigl(\{d_1, \ldots, d_{l-1}\}\bigr)\subset C$ and $d^{\sup}(\gamma_l, \gamma_{l-1}) < \frac{1}{2^{l}}$ . Since $X$ is locally path-connected, there exists an open path-connected neighborhood $U_{k}$ of $\gamma_{k-1}(d_k)$ inside $B_{\frac{1}{2^{k+1}}}\bigl(\gamma_{k-1}(d_k)\bigr)$. Since $C$ is dense in $X$, there exists a $c_{k} \in C \cap U_{k}$. 
        Choose $[a_{k}, b_{k}] \subset \gamma_{k-1}^{-1}(U_{k})\backslash \{ d_1, \ldots, d_{k-1}\}$ to be a closed neighborhood of $d_k$. Then let $\gamma_k|_{I \backslash (a_k, b_k)} = \gamma_{k-1}|_{I \backslash (a_k, b_k)}$, $\gamma_k|_{[a_k, d_k]}$ be a path in $U_k$ from $\gamma_{k-1}(a_k)$ to $c_k$, and $\gamma_k|_{[d_k, b_k]}$ be a path in $U_k$ from $c_k$ to $\gamma_{k-1}(b_k)$.  It is then immediate that $\gamma_k\bigl(\{d_1, \ldots, d_{k-1}\}\bigr)\subset C$ and $d^{\sup}(\gamma_k, \gamma_{k-1}) < \frac{1}{2^k}$.
		
		Thus $(\gamma_{k})$ is a Cauchy sequence under the  sup metric and converges to a continuous path $\gamma$.  Since $\gamma_n(d_k) = c_k\in C$, for all $n> k$, $\gamma(d_k) =c_k\in C$ for all $k$. Hence $\gamma^{-1}{(C)}$ contains the dyadic rationals in $(0,1)$ and is thus dense in $I$.
	\end{proof}

Recall from Definition \ref{BerberingDefinition} that $\beta_i : I \ra \B X$ is a loop that traverses a fixed path in $X$ from $x_0$ to $d_i$, travels around $C_i$ once counterclockwise, and returns along the same path. When $X$ is simply connected, the homotopy class of $\beta_i$ does not depend on the choice of path from $x_0$ to $d_i$.

	\begin{lemma} \label{FreeGroupOfBetasAndSpanier}
		Let $(X, x_0)$ be a simply connected Peano continuum. For every open cover $\mathcal{U}$ of $\B X$, there is an $N\in \N$ such that $\pi_1(\B X, x_0) = \langle [\beta_1], \cdots, [\beta_N], \pi_1(\B X, \mathcal{U}) \rangle$.
	\end{lemma}
    
	\begin{proof}
           
        If $\mathcal{U}$ is not an open cover by path-connected sets, the set of path components of elements of $\mathcal{U}$ is such a cover. Since these covers have the same Spanier group, we may assume without loss of generality that $\mathcal{U}$ is a cover by path-connected sets. 
    
        Since $\B X$ is compact, $\mathcal{U}$ has a Lebesgue number $\epsilon$. There is an $N \in \N$ such that $\diam (C_n) < \epsilon$ for all $n \geq N$. Fix $[\alpha] \in \pi_1(\B X)$.  Since $\alpha$ is continuous, there exists a $\delta > 0$ such that if $|x-y| < \delta$, then $d\bigl( \alpha(x), \alpha(y) \bigr) < \frac{\epsilon}{2} $.

         Note that $\alpha^{-1}\bigl( \B X \backslash X \bigr)$ is a countable union of disjoint open intervals and only finitely many of these intervals have diameter greater  than $\delta/2$.  Thus we can choose $t_i\in \alpha^{-1}\bigl(X \bigr)$ such that $0 = t_0 < t_1 < \cdots t_n = 1$, and either $|t_{i+1} - t_i | < \delta$ or $(t_i, t_{i+1})$ is a component of $\alpha^{-1}\bigl( \B X \backslash X \bigr)$.
        
        
        For $1 \leq i \leq n$, let $\gamma_i : (I, 0, 1) \to\bigl(X, x_0, \alpha(t_i)  \bigr)$ be any path.  Since $\gamma_0$ and $\gamma_n$ are loops in the simply connected space $X$, $\alpha$ is homotopic to $*_i \bigl( \gamma_i * \alpha|_{[t_i, t_{i+1}]} * \overline{\gamma}_{i+1}  \bigr)$.  Again, since $X$ is simply connected, $\gamma_i*\alpha|_{[t_i, t_{i+1}]}* \overline\gamma_{i+1}$ is homotopic to $\gamma_i*\alpha|_{[t_i, t_{i+1}]}*\bigl(\pi\circ \overline{\alpha|_{[t_i, t_{i+1}]}}\bigr)* \overline\gamma_{i}$. For conciseness, let $\eta_i = \pi\circ \overline{\alpha|_{[t_i, t_{i+1}]}}$.

        Now, for $0 < t_i < 1$, if $|t_{i+1} - t_i| < \delta$, then $\diam \big( \alpha([t_{i}, t_{i+1}]) \big) < \epsilon$. Since $\epsilon$ is the Lebesgue number of $\mathcal{U}$, $\im \alpha|_{t_i, t_{i+1}} \subset U$ for some $U \in \mathcal{U}$. Observe that $\im\bigl(\eta_i\bigr)\subset \im(\alpha|_{[t_i, t_{i+1}]}\bigr)$. Thus $\gamma_i*\alpha|_{[t_i, t_{i+1}]}*\eta_i* \overline\gamma_{i} \in \pi_1(\B X, \mathcal{U})$.

        In the case that $|t_{i+1} - t_i| \geq \delta$, by our choice of $t_i$'s, this is the preimage under $\alpha$ of some $C_j$ with $j \leq N$. Thus $\gamma_i*\alpha|_{[t_i, t_{i+1}]}*\eta_i* \overline\gamma_{i} \cong \beta_j$ or $\overline{\beta_j}$.

        Now, we show that $\alpha \cong *_i \bigl( \gamma_i * \alpha|_{[t_i, t_{i+1}]} *\eta_i * \overline{\gamma}_i  \bigr)$. First, observe that for $i > 1$, $\eta_i(0) = \alpha(t_i) = \gamma_{i-1}(1)$ and that $\eta_i(1) = \alpha(t_{i-1}) = \gamma_{i-1}(0)$. Thus $\eta_i * \overline{\gamma_i} * \gamma_{i+1}$ is a loop in $(X, \mathbf{0})$ based at $\alpha(t_{i-1})$. Since $X$ is simply connected, this path is null homotopic. Repeating this for each $1 < i \leq n$, we get finitely many homotopies that together show that $*_i \bigl( \gamma_i * \alpha|_{[t_i, t_{i+1}]} *\eta_i * \overline{\gamma}_i  \bigr) \cong *_i \alpha|_{[t_i, t_{i+1}]} = \alpha$.
		
		Thus $\alpha$ can be written as the finite concatenation of $\beta_j$'s (and their inverses) with $j \leq N$ and elements of the Spanier group with respect to $\mathcal{U}$. Since $\alpha$ was arbitrary, $\pi_1(\B X) \subset \langle [\beta_1], \cdots, [\beta_N], \pi_1(\B X, \mathcal{U}) \rangle$. Since this group is already a subgroup of $\pi_1(\B X)$, they must be equal.
	\end{proof}
    	
	\begin{lemma} \label{uniqueAlpha}
		Let $X$ be a simply connected, locally simply connected Peano continuum.  Suppose that $\varphi: \pi_1(\B X, x_0) \rightarrow \pi_1(\E , \mathbf{0})$ is a homomorphism such that $X = W_\varphi(X)$. There exists a unique $[\alpha] \in \pi_1(\E, \mathbf{0})$ with the following property: 
        
        \begin{center}
		\begin{minipage}{4.5in}
		      For any $ f:(\E, \mathbf{0}) \rightarrow (\B X, f(\mathbf{0}))$ and any path $\gamma$ in $X$ from $f(\mathbf{0})$ to $x_0$, $\varphi \circ \hat{\gamma} \circ f_* = \hat{\alpha} \circ g_*$ for some $g: (\E,  \mathbf{0}) \rightarrow (\E,  \mathbf{0})$.
        \end{minipage}
        \end{center}
        
	\end{lemma}

	\begin{proof}
    
		Let $D=\{d_1, d_2, \ldots\}$ be the countable subset of $X$ used to construct the berbering $\B X$. Since $X = W_\varphi(X)$, $\B X$ must be a well berbering of $X$.

        We will first consider the case where for $i\in\{0,1\}$,  $f_i:(\E,  \mathbf{0}) \rightarrow (\B X, f_i(\mathbf{0}))$ such that  $\varphi \circ \hat{\gamma_i} \circ f_{i*}|_{\pi_1(\E_n, {\bf0})}$ is non-trivial for all $n$ and $\gamma_i: I\to X$ is a path from $f_i(\mathbf{0})$ to $x_0$. After demonstrating the existence and uniqueness of the desired $[\alpha] \in \pi_1(\E, \mathbf{0})$ for functions such as these, we will demonstrate that the claim holds for any other choice of function for the same class $[\alpha]$.
        
        Since $X = W_\varphi(X)$, $ \{d_j \mid \varphi(\beta_j) \neq 1 \}$ is dense in $X$. Using Lemma \ref{denseArc}, we can find a path $\gamma_i'$ with the same endpoints as $\gamma_i$ such that $\gamma_i'^{-1}\bigl( \{d_i\mid \varphi(\beta_i) \neq 1 \}\bigr)$ contains a countable  dense $\{a_1^i, a_2^i, \cdots\}$ subset of $(0,1)$. Since $X$ is simply connected, $\hat{\gamma_i}$ depends only on the endpoints of $\gamma _i$, so in the interest of simpler notation we may assume that $\gamma_i = \gamma_i'$. Let $l_{j}^i$ be the index such that $\gamma_i(a_j^i) = d_{l_{j}^i}$.  Then we can define $Y= \bigl(\{0\}\times \E\bigr)\cup \bigl(\{1\}\times \E\bigr) \cup \bigl(\cup_{i,j} a_j^i\times \tilde C_{l_j^i}\bigr)  \cup \bigl( I \times \{ \mathbf{0} \} \bigr) \subset I\times \E$. Let $y = (\frac{1}{2}, \mathbf{0}) \in Y$. Let $j_i: \E \to \{i\}\times \E \subset Y$ be the homeomorphism sending $s$ to $(i,s)$ for all $s\in \E$. Let $\eta_i$ be a parameterization of the arc in $Y$ from $(i, {\bf0})$ to $y$.
		
		Let $f: Y \rightarrow \B X$ be given by
		\[
		f \bigl( t,s \bigr) =
		\begin{cases}
			f_0(s) & \text{if } t=0,  \\
			f_1(s) & \text{if } t=1, \\
                \bigl(\gamma_0*\overline\gamma_1(t),s\bigr) & \text{else. }

		\end{cases}
		\]
		
         It is immediate that the component functions of $f$ are continuous when restricted to each of the following closed subsets $\{0\}\times \E$, $\{1\}\times \E$, and  $\bigl(\cup_{i,j} a_j^i\times \tilde C_{l_j^i}\bigr)  \cup \bigl( I \times \{ \mathbf{0} \} \bigr) $. Hence $f$ is continuous. Note that $f \circ j_i = f_i$ and $f \circ \eta_i(t) = \bigl(\gamma_i(t), {\bf0} \bigr)$ for all $t\in [0,1]$ and for $i\in\{ 0,1\}$. 
         By Theorem \ref{Eda1DimThm}, there exists a continuous function $g_0: \E \to \E$ and a path $\alpha_0: (I,0,1)\to (\E, g_0(0), {\bf0})$ such that $\hat{ \alpha }_0 \circ g_0 = \varphi \circ \hat{\gamma_0} \circ f_{0*}$ (the top right parallelogram commutes in the diagram below). Again, since $Y$ is a one-dimensional Peano continuum, there exists a continuous function $g: Y \to \E$ and a path $\alpha: (I,0,1)\to (\E, g(0), {\bf0})$ such that  $\varphi \circ  f_*= \hat\alpha\circ g_*$ (the bottom triangle commutes). To show the top left parallelogram commutes, it suffices to show that $f_* \circ \hat{\eta}_0 \circ j_{0*} = \hat{\gamma}_0 \circ f_{0*} $. Observe that by applying several equalities already discussed, $f_* \circ \hat{\eta}_0 \circ j_{0*}([\beta]) = [f \circ \overline{\eta}_0] * [f \circ j_0 \circ \beta] * [f \circ\eta_0] = [\overline{\gamma}_0] * [f_0 \circ \beta] * [\gamma_0] = \hat{\gamma}_0 \circ f_{0*}([\beta])$ as desired.

         We then note that because $X = W_\varphi(X)$, $\varphi$ has uncountable image. Thus $g_0(\mathbf{0}) = \mathbf{0} = g(\mathbf{0})$, so $\alpha_0$ and $\alpha$ are loops.
		
\[\begin{tikzcd}
	&& {\pi_1(\mathbb{E}, \mathbf{0})} \\
	{\pi_1(Y, (0, \mathbf{0}))} && {\pi_1(\mathbb{E}, \mathbf{0})} && {\pi_1{(\mathbb{B}X,f_0(\mathbf{0}) )}} \\
	{\pi_1(Y,y)} &&&& {\pi_1(\mathbb{B}X,x_0)}
	\arrow["{j_{0*}}"', from=1-3, to=2-1]
	\arrow["{\hat{\alpha}_0 \circ g_{0*}}"{pos=0.6}, from=1-3, to=2-3]
	\arrow["{f_{0*}}", from=1-3, to=2-5]
	\arrow["{\hat\eta_0}"', from=2-1, to=3-1]
	\arrow["{\hat{\gamma}_0}", from=2-5, to=3-5]
	\arrow["{\hat{\alpha} \circ g_*}", from=3-1, to=2-3]
	\arrow["{f_*}", from=3-1, to=3-5]
	\arrow["\varphi"', from=3-5, to=2-3]
\end{tikzcd}\]
        
        Since $\varphi \circ \hat{\gamma_i} \circ f_{i*}|_{\pi_1(\E_n, {\bf0})}$ is non-trivial for all $n$, by Lemma \ref{nontrivialHomomorphismSendsSomeCircleNontrivially}, $ \hat{\alpha_0} \circ g_{0*}([\delta_k])$ is nontrivial for infinitely many $k$.  Observe that because the diagram commutes, $\hat{\alpha} \circ g_*  \circ \hat{\eta_0} \circ j_{0*}([\delta_k]) = \hat{\alpha_0} \circ g_{0*}([\delta_k])$ for all $k$. Thus $I \times \{ \mathbf{0} \} \subset W_{g_*}(Y) $. Hence by Lemma \ref{collapsegwild}, $g_* \circ \eta_0(s) = \mathbf{0}$ for all $s \in I$. Then $\overline{\alpha} * (g \circ \delta_k) * \alpha \cong \overline{\alpha_0} * (g_0 \circ \delta_k) * \alpha_0 $.  Hence  $(\alpha_0 * \overline{\alpha}) * (g \circ \delta_k) * \overline{(\alpha_0 * \overline{\alpha})} \cong g_0 \circ \delta_k $. 
        
        Since $\hat\alpha_0$ and $\hat\alpha$ are injective, $ g_{0}\circ\delta_k$ and $ g \circ \delta_k$ are essential for infinitely many $k$. By the continuity of $g$ and $g_0$, $\{g_0 \circ \delta_k\}$ and $\{g \circ \delta_k\}$ are null sequences. Thus by Lemma 2.10 from \cite{ConnerKent2019}, $\alpha_0 * \overline{\alpha}$ is homotopic to the constant path. Hence $[\alpha] = [\alpha_0]$.
		
		The same arguments apply equally well for any path $\alpha_1$ and function $g_1$ such that $\varphi \circ \hat{\gamma_1} \circ f_{1*} = \hat{\alpha_1} \circ g_1$, the existence of which is guaranteed by Theorem \ref{Eda1DimThm}. Thus $[\alpha] = [\alpha_1]$ and $[\alpha_1] = [\alpha_0]$. Thus, this class $[\alpha]$ satisfies the condition for any $f: (\E,  0) \rightarrow (\B, f(\mathbf{0}))$ and path $\gamma$ with the properties assumed in this case.

        We now consider the other possible case. If $\varphi \circ \hat{\gamma} \circ f_*|_{\pi_1(\E_n, {\bf0})}$ is trivial for some $n$, then $\varphi \circ \hat{\gamma} \circ f_*$ factors through the homomorphism $r_*: \pi_1(\E, {\bf0})\to\pi_1\bigl( \bigcup_{i=1}^n \tilde C_i, {\bf0})$ induced by the retract $r: \E\to \bigcup_{i=1}^n \tilde C_i$. Then for any path $\alpha$, there exists a continuous function $g': \bigcup_{i=1}^n \tilde C_i \to \E$ such that  $\hat{\overline\alpha}\circ \varphi \circ \hat{\gamma} \circ f|_{*}= (g'\circ r)_*$. Composing by $\hat{\alpha}$ on both sides, we see that $g = g'\circ r$ satisfies the desired condition.
	\end{proof}
	
	\begin{lemma} \label{smallCirclesToSmallCircles}
		The $[\alpha]$ obtained in the previous lemma has the following property: Let $w_i$ be the unique reduced representative of $\hat{\overline{\alpha}} \circ \varphi([\beta_i])$. Then $\lim\limits_{i \ra \infty} \diam(w_i) = 0$.
	\end{lemma}
	\begin{proof}
		
		Let $\varphi: \pi_1(\B X, x_0) \rightarrow \pi_1(\E,  \mathbf{0})$ be a homomorphism such that $X = W_\varphi(\B X)$. Let $\alpha$ be a representative of the unique homotopy class of loops provided by Lemma $\ref{uniqueAlpha}$. We will prove that given a circle $\tilde C_k \subset \E$, $\tilde C_k \cap \im(w_i) = \{ \mathbf{0} \}$ for all but finitely many $i$. 
		
		Fix $k \in \N$. Suppose by way of contradiction that $\im (w_i)$ intersects $\tilde C_k - \{ \mathbf{0} \}$ for infinitely many $i$. Let $J = \big\{ i \in \N \mid w_i \cap\big(\tilde C_k - \{ \mathbf{0} \} \big) \neq \emptyset \big\}$. By the compactness of $X$, $\{ d_j \mid j \in J \}$ contains a subsequence $\{ d_{j_n} \}$ that converges to some point $x$. Let $\eta_{i}$ be a loop that starts at $x$, traverses a path in $X$ from $x$ to $d_i$ with small diameter, travels around $C_{i}$ once counterclockwise, and then returns along the same path to $x$. Observe that by choosing conjugating paths appropriately the $\eta_{j_n}$'s are a null sequence of loops. Thus there exists a continuous $f : \E \to \B X$ such that $f_*([\delta_{j_n}]) = [\eta_{j_n}]$.

		
		
		
		Let $\gamma$ be a path in $X$ from $x_0$ to $x$. By Lemma $\ref{uniqueAlpha}$ there exists a continuous $g: \E \ra \E$ such that $\varphi \circ \hat{\gamma} \circ  f_* = \hat{\alpha} \circ g_*$. Observe that $\hat{\gamma} \circ  f_*([\delta_{j_n}]) = [\beta_{j_n}]$.  Hence,  $g_*([\delta_{j_n}]) = \overline{\alpha} \circ \varphi ([\beta_{j_n}]) = [w_{j_n}]$. Since $w_{j_n}$ intersects $\tilde C_k - \{ \mathbf{0} \}$ and is reduced, it goes entirely around $\tilde C_k$. Thus, there is a point on each $\tilde C_{j_n}$ that $g$ maps to the north pole of $\tilde C_k$. However, this sequence of points converges to $\mathbf{0}$ while its image under $g$ does not. This contradicts the continuity of $g$. Thus $\tilde C_k \cap \im (w_i) = \{ \mathbf{0} \}$ for all but finitely many $i$.
	\end{proof}
	

    With these results, we can now prove the main theorem of this section.
	
	\begin{proof}[Proof of Theorem \ref{centralTheoremAdam}]
		Let $\alpha$ be a representative of the unique homotopy class of loops provided by Lemma $\ref{uniqueAlpha}$. Let $w_i$ be the unique reduced representative of $\hat{\overline{\alpha}} \circ \varphi([\beta_i])$. 


        Let $q: I \to \S^1$ be the quotient map identifying the endpoints of $I$. For each $i \in \N$ there is a function $g_i: C_i \rightarrow \E$ that satisfies $w_i(x) = g_i \circ q(x) $ for all $x \in I$. Since $q(0) = d_i$ and $w_i$ is a loop based at $\mathbf{0}$, $g_i(d_i) = \mathbf{0}$.
		
		Let $f: \B X \rightarrow \E$ be given by
		\[
		f(x) =
		\begin{cases}
			\mathbf{0} & \text{if } x \in X, \\
			g_i(x) & \text{if } x \in C_i. \\
		\end{cases}
		\]
		

        By Lemma 2.1 from \cite{cc1}, $f$ is continuous. (This lemma is analagous to Lemma $ \ref{lem: berbering continuous}$ in our paper for mappings into $\E$.)

		Now we will demonstrate that $\hat{\alpha} \circ f_* = \varphi$. Let $[\eta] \in \pi_1(\B X, x_0)$ be given.
		
		
		It is a well known result of Morgan and Morrison \cite{mm} that for $a,b \in \pi_1(\E)$, $a = b$ if and only if $q_{n*}(a) = q_{n*}(b)$ for all $n$, where $q_n: \E\ra \bigcup_{i=1}^n \tilde C_i$ collapses all circles with index larger than $n$ to the base point. We will show that $q_{n*} \circ \varphi(\eta) = q_{n*} \circ \hat{\alpha} \circ f_* (\eta)$ for all $n$, hence $\hat{\alpha} \circ f_* (\eta) = \varphi (\eta)$. Thus let $n \in \N$ be given.
		
		
		Since $\pi_1(\bigcup_{i=1}^n \tilde C_i , \mathbf{0})$ is a free group, it is slender. Thus by Lemma 3.1 in \cite{Eda2005}, there exists $\epsilon$ such that $q_{n*} \circ \varphi([\mu * \gamma * \overline{\mu}]) = q_{n*} \circ \hat{\alpha} \circ f_*([\mu * \gamma * \overline{\mu}]) = 1$ for any loop $\gamma: I \to \B X$ such that $\diam ( \im \gamma ) < \epsilon$ and any path $\mu$ from $x_0$ to $\gamma(0)$.

		Let $\mathcal{U}$ be an open cover of $\B X$ by $\epsilon/2$-balls. Then $\pi_1(\B X, \U)$ is contained in the kernel of both $q_{n*} \circ \varphi$ and $ q_{n*} \circ \hat{\alpha} \circ f_*$. By Lemma $\ref{FreeGroupOfBetasAndSpanier}$, $[\eta] = [ \gamma_1 * \cdots * \gamma_{2k+1} ]$ where  $[\gamma_j] = [\beta_i]$ or $[\gamma_j] = [\overline{\beta_i}]$ when $i$ is even and $[\gamma_i]\in \pi_1(\B X, \U)$ for odd $i$. Thus
        
        \begin{align*}
            q_{n*} \circ \varphi([\eta]) &= q_{n*} \circ \varphi([\gamma_2 * \gamma_4*\cdots * \gamma_{2k}]) \\& = \big(q_{n*} \circ \varphi([\gamma_2])\big) * \big(q_{n*}\circ\varphi([\gamma_4])\big) *\cdots * \big(q_{n*} \circ \varphi([\gamma_{2k}])\big).
        \end{align*}

        Similarly, \begin{align*} q_{n*} \circ \hat{\alpha} \circ f_*&([\eta])  \\ &= \big( q_{n*} \circ \hat{\alpha} \circ f_*([\gamma_2]) \big) * \big( q_{n*} \circ \hat{\alpha} \circ f_*([\gamma_4]) \big) *\cdots * \big(  q_{n*} \circ \hat{\alpha} \circ f_*([\gamma_{2k}]) \big).  \end{align*}



        Since $\hat{\alpha} \circ f_*([\beta_i]) = \varphi([\beta_i])$ for all $i$, we have $q_{n*} \circ \varphi([\eta]) = q_{n*} \circ \hat{\alpha} \circ f_*([\eta])$. Thus $\hat{\alpha} \circ f_* = \varphi$.
	\end{proof} 

\begin{remark}
    While the hypothesis $X= W_\varphi(X)$ was strongly used in the proof of Theorem \ref{centralTheoremAdam}, the authors believe that the result will likely hold without any hypothesis on $W_\varphi(X)$.
\end{remark}

	\bibliographystyle{amsplain}
	\bibliography{bib}
	
\end{document}